\documentclass[11pt,a4paper]{article}
\usepackage[T1]{fontenc}
\usepackage{lmodern}
\usepackage{microtype}
\usepackage[margin=2.5cm]{geometry}
\usepackage{amsmath,amssymb,amsthm}

\usepackage{tikz}
\usetikzlibrary{arrows.meta,decorations.markings,decorations.pathmorphing,backgrounds,patterns}
\tikzset{
  vertex/.style = {circle, fill, inner sep=1.5pt},
}

\usepackage[colorlinks=true, allcolors=blue]{hyperref}

\theoremstyle{plain}
\newtheorem{theorem}{Theorem}[section]
\newtheorem{lemma}[theorem]{Lemma}
\newtheorem{problem}{Problem}
\newtheorem{corollary}[theorem]{Corollary}

\theoremstyle{remark}
\newtheorem{remark}[theorem]{Remark}

\theoremstyle{definition}
\newtheorem{examplex}[theorem]{Example}
  {\pushQED{}\examplex}
  {\popQED\endexamplex}

\DeclareMathOperator{\Exp}{Exp}

\DeclareMathOperator{\Law}{Law}
\newcommand{\eqd}{\overset{d}{=}} 

\title{Non-identifiability of a contact graph from ordered infection times}
\author{
Marko Lalovic,\textsuperscript{1}
and Istv\'an Z. Kiss\textsuperscript{1,2}
\medskip\\
{\small 1. Network Science Institute, Northeastern University London, London, United Kingdom}\\
{\small 2. Department of Mathematics, Northeastern University, Boston, MA, USA}
}
\date{}

\begin{document}
\maketitle

\begin{abstract}
Suppose we observe only the times of successive infections in a susceptible--infected (SI) process. Does their joint law identify the underlying contact graph up to isomorphism? For every $n\ge 26$, we construct two non-isomorphic connected simple graphs on $n$ vertices whose diameters differ by one, together with a fixed bijection between their vertex sets. For every transmission rate $\beta>0$ and every pair of corresponding seeds, the ordered infection times have the same joint law on both graphs. Consequently, under equal prior probabilities for the two graphs, the optimal probability of choosing the correct graph is $1/2$, even when the observer chooses the seed for each of arbitrarily many outbreaks.
\end{abstract}


\section{Introduction}\label{sec:intro}

Suppose the only record of an outbreak on a contact network is a sequence of clicks, one at each infection time. Let the network be a connected simple graph $G=(V,E)$ on $n\ge 2$ vertices. In the susceptible--infected (SI) process, a single seed $s$ is infected at time $0$, infected vertices remain infected, and each edge from an infected vertex to a susceptible one transmits independently at rate $\beta>0$. The observed data are the ordered infection times $\tau(G,s)=(\tau_1,\ldots,\tau_n)$, where $0=\tau_1<\cdots<\tau_n$ almost surely. Equivalently, we observe the entire infection count trajectory $N(t)=\lvert\{k:\tau_k\le t\}\rvert$, since $\tau_k$ is the first time the count reaches $k$.

Write $\lambda(G,s)=\Law(\tau(G,s))$ for the \emph{rooted law} at $s$. If the seed $S$ is chosen uniformly from $V$, independently of the edge clocks, the \emph{total law} is~\footnote{We suppress $\beta$ in the notation, since multiplying all infection times by $\beta$ gives the rate-one law.}
\[
  \Lambda(G)=\Law(\tau(G,S)) =\frac{1}{n}\sum_{s\in V}\lambda(G,s).
\]

\begin{problem}\label{prob:main}
Does $\Lambda(G)$ determine $G$ up to isomorphism?
\end{problem}

The first waiting time already reveals the degree distribution. Conditional on $S=v$, the waiting time $\tau_2$ is exponential with rate $\beta d(v)$, where $d(v)$ is the degree of $v$. If $p_d$ is the
fraction of vertices of degree $d$, then
\[
  \Pr(\tau_2>t)
    = \frac{1}{n}\sum_{v\in V}e^{-\beta d(v)t}
    = \sum_{d=1}^{n-1}p_d x^d,
    \qquad x=e^{-\beta t}.
\]
For known $\beta$, the law of $\tau_2$ determines this polynomial on $(0,1]$ and hence all its coefficients $p_d$.

\begin{theorem}[Main result]\label{thm:main}
For every $n\ge 26$, there exist two non-isomorphic connected simple graphs $G$ and $H$ on $n$ vertices whose diameters differ by one. There is a bijection $\phi\colon V(G)\to V(H)$ such that, for every transmission rate
$\beta>0$,
\[
  \lambda(G,s)=\lambda(H,\phi(s)) \qquad\text{for every }s\in V(G).
\]
\end{theorem}

Averaging gives $\Lambda(G)=\Lambda(H)$. More generally, once we identify the vertex sets of $G$ and $H$ via $\phi$, any seed distribution gives the same law of ordered infection times on both graphs.

Suppose we go one step further and let the observer choose the seed of each successive outbreak. The choice may depend on all previously chosen seeds and observed infection times. Given this history, the observer's strategy specifies a distribution for the next seed. Since each outbreak uses fresh independent edge clocks, Theorem~\ref{thm:main} implies that the conditional joint law of the seed and the infection times in the next outbreak is the same on both graphs. By induction, the joint law of all chosen seeds and observed infection times is the same on both graphs, however many outbreaks are observed. With equal prior probabilities for $G$ and $H$, every test based on these data therefore has probability $1/2$ of choosing the correct graph.

\paragraph{Related work.}
Vertex-labelled infection traces can reveal edges of the underlying graph~\cite{abrahao2013tracecomplexitynetworkinference}. Under suitable degree-separation assumptions, the SI infection count alone allows one to estimate the infection times of high-degree vertices with high probability~\cite[Section~2.2]{brandenberger2025detectingabruptchangespoint}. Di~Lauro et~al.~\cite{dilauro2020networkinference} infer the class of the underlying network from infection counts sampled at discrete times during a single susceptible--infected--susceptible (SIS) outbreak. For deterministic SIS dynamics on weighted graphs, Keliger and Horv{\'a}th~\cite{keliger2026epidemiccurve} show that reconstructing a large network from its epidemic trajectories can be ill-conditioned. Benjamini et~al.~\cite{benjamini2006waiting} study what can be reconstructed from the return times of a simple random walk to a fixed vertex. They construct non-isomorphic rooted graphs whose return-time sequences have the same law at the specified roots. Our result concerns the entire SI infection count trajectory and establishes equality of its law for every pair of corresponding seeds under a fixed bijection between the vertex sets of two non-isomorphic graphs.

\paragraph{Notation.}
We use the first-passage representation of the SI process. Assign independent weights $X_e\sim\Exp(\beta)$ to the edges of $G$. For $e=\{u,v\}$, write $X_{uv}=X_{vu}=X_e$. This weight is the waiting time for transmission across the edge after its first endpoint becomes infected. Transmission occurs if the other endpoint remains susceptible until then. Define the distance
\[
  D_G(u,v)=\min_{\pi:u\to v}\sum_{e\in\pi}X_e,
\]
where the minimum is over all paths $\pi$ from $u$ to $v$ in $G$. Starting from $s$, vertex $v$ is infected at time $D_G(s,v)$. For a second graph $G'$, we use primed variables $X'_{uv}$ for its edge weights.

\paragraph{Proof outline.} 
In Section~\ref{sec:same-rooted-law}, we subdivide a triangle edge in one copy of the triangular prism and a matching edge in another. The resulting graphs have the same rooted law at their new vertices. In Section~\ref{sec:same-total-law}, we glue two copies of each rooted graph to the ends of an edge in two different arrangements. This gives two graphs on $26$ vertices. By the gluing lemma, their rooted laws agree at every pair of corresponding seeds. Replacing the joining edge by a longer path gives the result for every $n>26$.

\section{A pair with the same rooted law}\label{sec:same-rooted-law}
\subsection{Subdividing an edge}\label{sec:lemma-1}

This subsection starts with two simple facts and ends with a lemma on subdividing an edge. In the next subsection we use it to construct two non-isomorphic graphs with the same rooted law at their new vertices.

First, an isomorphism $\phi\colon G\to G'$ preserves adjacency, so a run from $s$ has the same law as the run from $\phi(s)$:
\[
  \lambda(G,s)=\lambda(G',\phi(s)) \qquad\text{for every }s\in V(G).
\]

Second, if $G$ is vertex-transitive, an automorphism can send any vertex to any other, so its rooted law is the same at every vertex:
\[
  \lambda(G,u)=\lambda(G,v) \qquad\text{for all }u,v\in V(G).
\]

The following lemma relies on the memoryless property of the exponential edge weights.

\begin{lemma}\label{lem:subdivide}
Let $G=(V,E)$ be a connected graph on $n$ vertices, and let $\{a,b\}\in E$ be an edge whose endpoints have the same rooted law,
\[
  \lambda(G,a)=\lambda(G,b).
\]
Let $G'$ be the graph obtained by subdividing this edge with a new
vertex $r$. Write $\tau(G,a)=(0,\tau_2,\dots,\tau_n)$, and let
$M\sim\Exp(2\beta)$ be independent of this vector. Then
\[
  \tau(G',r)\eqd (0,M,M+\tau_2,\dots,M+\tau_n).
\]
\end{lemma}

\begin{figure}[htbp]
  \centering
\newcommand{\Ttwo}{1.35}
\newcommand{\Tthree}{3.10}
\newcommand{\Mwait}{1.05}

\newcommand{\countaxes}[2]{%
  \draw[axis] (0,0) -- ({#2+.95},0) node[right] {$t$};
  \draw[axis] (0,0) -- (0,{#1+.85}) node[left=1pt] {$N(t)$};
  \foreach \k in {1,...,#1}
    \draw (0,\k) -- (-.06,\k) node[left,inner sep=2pt] {$\k$};
  \draw (0,0) -- (0,-.10) node[below,inner sep=2pt] {$0$};
}

\newcommand{\jumptick}[3]{%
  \draw[guide] ({#1},0) -- ({#1},#2);
  \draw ({#1},0) -- ++(0,-.10) node[below,inner sep=2pt] {$#3$};
}

\begin{tikzpicture}[
  font=\small,
  heading/.style={font=\normalsize\bfseries},
  vertex/.style={circle,fill=black,inner sep=0pt,outer sep=0pt,minimum size=4pt},
  every label/.style={inner sep=2pt}, label distance=1.5pt,
  changed edge/.style={line width=1.15pt},
  seed ring/.style={draw,line width=.65pt},
  axis/.style={-{Stealth[length=4pt,width=4pt]},line width=.5pt},
  guide/.style={draw=black!35,densely dotted,thin},
  plateau/.style={line width=.85pt},
  open point/.style={fill=white,line width=.55pt},
  common sides/.pic={
    \node[vertex,label=left:$a$]  (-a) at (-1.18,0) {};
    \node[vertex,label=right:$b$] (-b) at (1.18,0) {};
    \node[vertex,label=above:$v$] (-v) at (0,1.15) {};
    \draw[black!70,line width=.65pt] (-a) -- (-v) -- (-b);
  },
  original trace/.pic={
    \draw[plateau] (0,1) -- (\Ttwo,1)
                   (\Ttwo,2) -- (\Tthree,2)
                   (\Tthree,3) -- ++(.68,0);
    \foreach \x/\y in {0/1,\Ttwo/2,\Tthree/3}
      \fill (\x,\y) circle[radius=1.5pt];
    \foreach \x/\y in {\Ttwo/1,\Tthree/2}
      \draw[open point] (\x,\y) circle[radius=1.5pt];
  }
]
\node[heading] at (1.88,4.98) {$G$ with seed $a$};
\pic (old) at (1.88,3.03) {common sides};
\draw[changed edge] (old-a) -- node[above] {$X_{ab}$} (old-b);
\draw[seed ring] (old-a.center) circle[radius=4pt];

\begin{scope}[y=.39cm]
    \countaxes{3}{\Tthree}
    \jumptick{\Ttwo}{2}{\tau_2}
    \jumptick{\Tthree}{3}{\tau_3}
    \pic {original trace};
\end{scope}

\begin{scope}[xshift=5.95cm]
    \node[heading] at (2.40,4.98) {$G'$ with seed $r$};
    \pic (new) at (2.40,3.03) {common sides};
    \node[vertex,label=below:$r$] (r) at (2.40,2.43) {};
    \draw[changed edge] (new-a) -- node[above=1pt] {$X_{ra}'$} (r)
                                -- node[above=1pt] {$X_{rb}'$} (new-b);
    \draw[seed ring] (r.center) circle[radius=4pt];
    
    \begin{scope}[y=.39cm]
      \countaxes{4}{\Mwait+\Tthree}
      \jumptick{\Mwait}{2}{M}
      \jumptick{\Mwait+\Ttwo}{3}{M+\tau_2}
      \jumptick{\Mwait+\Tthree}{4}{M+\tau_3}
      \draw[plateau] (0,1) -- (\Mwait,1);
      \fill (0,1) circle[radius=1.5pt];
      \draw[open point] (\Mwait,1) circle[radius=1.5pt];
      \pic at (\Mwait,1) {original trace};
    \end{scope}
\end{scope}
\end{tikzpicture}
  \caption{The triangle $G=K_3$ and the graph $G'$ obtained by subdividing one edge with a new vertex $r$. The initial waiting time $M$ from $r$ shifts the infection times from $\tau_k$ to $M+\tau_k$.}
  \label{fig:triangle-subdivision}
\end{figure}
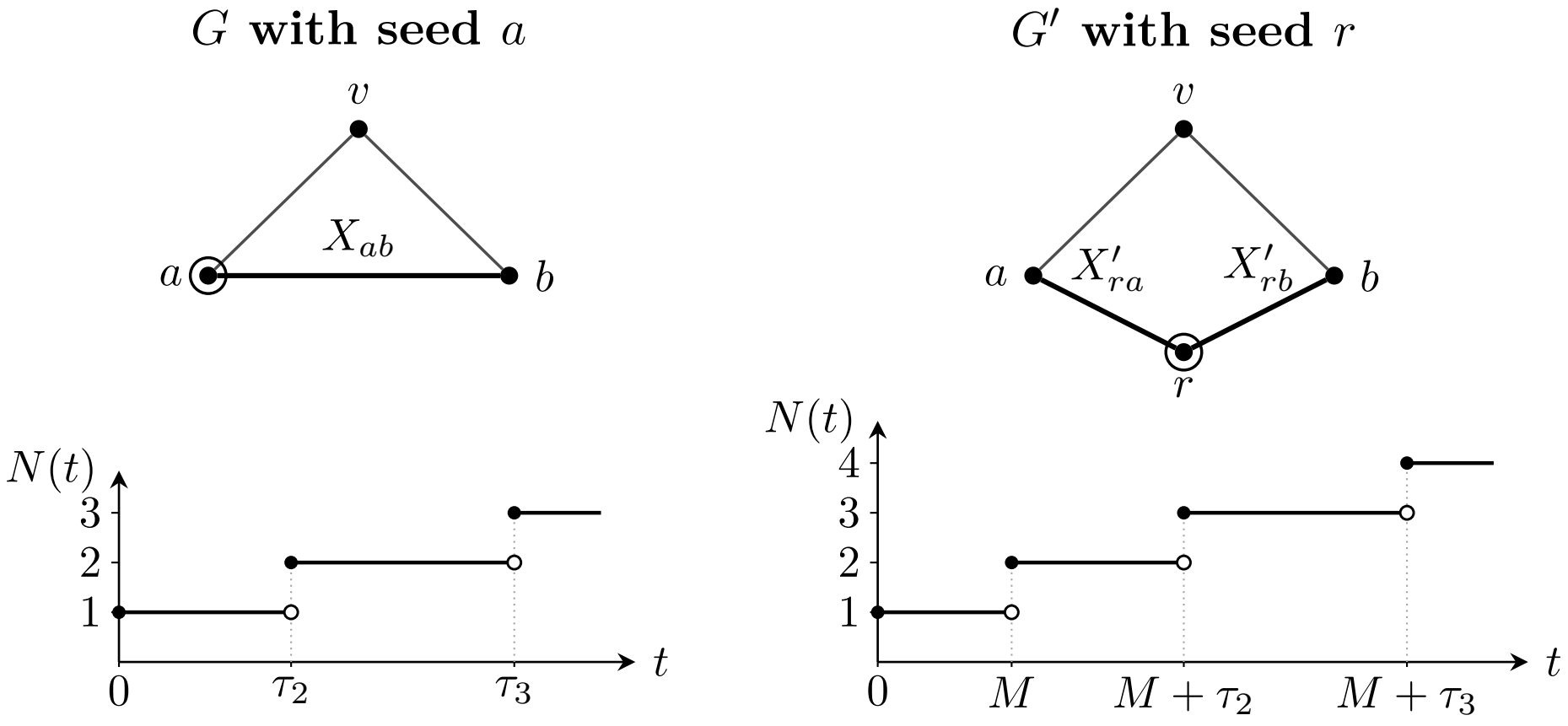

Figure~\ref{fig:triangle-subdivision} illustrates the lemma for the
triangle $K_3$, whose vertices have the same rooted law by symmetry.

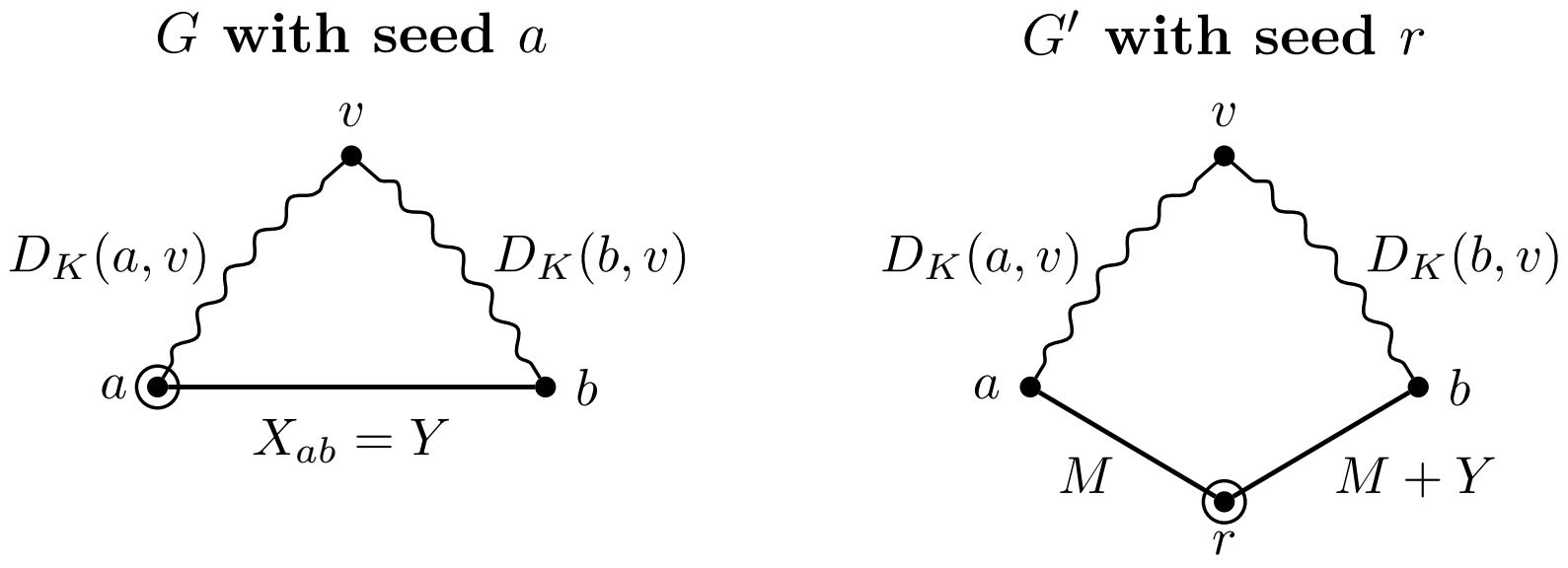
\begin{figure}[htbp]
  \centering
  \begin{tikzpicture}[
  font=\small,
  heading/.style={font=\normalsize\bfseries},
  vertex/.style={circle,fill=black,inner sep=0pt,outer sep=0pt,minimum size=4pt},
  every label/.style={inner sep=2pt}, label distance=1.5pt,
  weighted edge/.style={line width=.9pt},
  distance path/.style={line width=.65pt,decorate,
    decoration={snake,amplitude=1.4pt,segment length=9pt,
      pre length=3pt,post length=3pt}},
  seed/.style={draw,line width=.65pt},
  common distances/.pic={
    \node[vertex,label=left:$a$]  (-a) at (-1.30,0) {};
    \node[vertex,label=right:$b$] (-b) at (1.30,0) {};
    \node[vertex,label=above:$v$] (-v) at (0,1.55) {};
    \draw[distance path] (-a) to[bend left=9]
      node[midway,left=3pt] {$D_K(a,v)$} (-v);
    \draw[distance path] (-b) to[bend right=9]
      node[midway,right=3pt] {$D_K(b,v)$} (-v);
  }
]
\node[heading] at (0,2.38) {$G$ with seed $a$};
\pic (orig) {common distances};
\draw[weighted edge] (orig-a) -- node[below=2pt] {$X_{ab}=Y$} (orig-b);
\draw[seed] (orig-a.center) circle[radius=4pt];

\begin{scope}[xshift=5.85cm]
    \node[heading] at (0,2.38) {$G'$ with seed $r$};
    \pic (sub) {common distances};
    \node[vertex,label=below:$r$] (r) at (0,-.77) {};
    \draw[weighted edge] (sub-a) -- node[below left,inner sep=2pt] {$M$} (r);
    \draw[weighted edge] (r) -- node[below right,inner sep=2pt] {$M + Y$} (sub-b);
    \draw[seed] (r.center) circle[radius=4pt];
\end{scope}
\end{tikzpicture}
  \caption{Distances from $a$ in $G$ and from $r$ in $G'$, when $a$ is reached first.}
  \label{fig:subdivision-proof}
\end{figure}

\begin{proof}
As in Section~\ref{sec:intro}, assign independent weights $X'_e\sim\Exp(\beta)$ to the edges of $G'$. Set
\[
  M=\min\{X'_{ra},X'_{rb}\}, \qquad Y=|X'_{rb}-X'_{ra}|.
\]
By memorylessness and symmetry, $M\sim\Exp(2\beta)$ and $Y\sim\Exp(\beta)$ are independent, and the first endpoint reached is uniformly distributed on $\{a,b\}$, independently of $(M,Y)$.

Let $K=G-ab$. Define weights on $G$ by taking $X_e=X'_e$ for $e\in E(K)$ and setting $X_{ab}:=Y$. These weights are i.i.d.\ $\Exp(\beta)$ and independent of both $M$ and the first endpoint reached.

Suppose $a$ is reached first, so $X'_{ra}=M$ and $X'_{rb}=M+Y$. Paths from $r$ enter $K$ through $a$ or $b$, as illustrated in Figure~\ref{fig:subdivision-proof}. Thus, for every $v\in V(G)$,
\[
D_{G'}(r,v) = M+\min\bigl\{D_K(a,v),\,Y+D_K(b,v)\bigr\} = M+D_G(a,v),
\]
where distances in $K$ are taken to be $\infty$ between different connected components.

If $b$ is reached first, the same argument gives $D_{G'}(r,v)=M+D_G(b,v)$. Since $\lambda(G,a)=\lambda(G,b)$, sorting the infection times gives
\[
  \tau(G',r)\eqd (0,M,M+\tau_2,\dots,M+\tau_n).
\]
\end{proof}


\subsection{Subdividing a vertex-transitive graph}\label{sec:lemma-2}

Take two copies of a vertex-transitive graph and subdivide one edge in each. Since all vertices of the original graph have the same rooted law, Lemma~\ref{lem:subdivide} gives the same law at the two new vertices. To obtain a non-isomorphic pair of graphs, we need edges in different automorphism orbits.

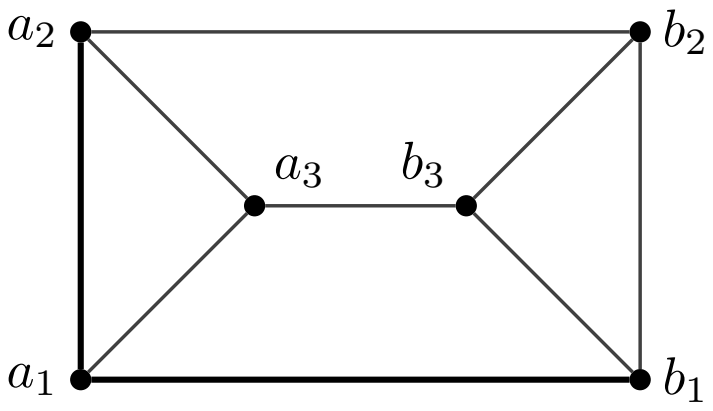
\begin{figure}[htbp]
  \centering
  \begin{tikzpicture}[
  font=\small,
  vertex/.style={circle,fill=black,inner sep=0pt,outer sep=0pt,minimum size=4pt},
  every label/.style={inner sep=2pt},
  prism edge/.style={draw=black!75,line width=.65pt},
  marked edge/.style={line width=1.15pt}
]
\node[vertex,label=left:$a_1$]        (a1) at (0,0) {};
\node[vertex,label=left:$a_2$]        (a2) at (0,2.30) {};
\node[vertex,label=above right:$a_3$] (a3) at (1.15,1.15) {};
\node[vertex,label=right:$b_1$]       (b1) at (3.70,0) {};
\node[vertex,label=right:$b_2$]       (b2) at (3.70,2.30) {};
\node[vertex,label=above left:$b_3$]  (b3) at (2.55,1.15) {};

\draw[prism edge] (a2) -- (a3) -- (a1);
\draw[prism edge] (b1) -- (b2) -- (b3) -- (b1);
\draw[prism edge] (a2) -- (b2);
\draw[prism edge] (a3) -- (b3);

\draw[marked edge] (a1) -- (a2);
\draw[marked edge] (a1) -- (b1);
\end{tikzpicture}
  \caption{The triangular prism $P$. The two thick edges, the triangle edge $a_1a_2$ and the matching edge $a_1b_1$, represent its two edge orbits.}
  \label{fig:prism}
\end{figure}

Let $P$ be the triangular prism, as shown in Figure~\ref{fig:prism}. It consists of two triangles $a_1a_2a_3$ and $b_1b_2b_3$, joined by the matching edges $a_i b_i$ for $i=1,2,3$. The following two automorphisms show that the triangular prism is vertex-transitive. The rotation $\rho$ sends $a_i$ to $a_{i+1}$ and $b_i$ to $b_{i+1}$, with indices taken modulo $3$. The automorphism $\varepsilon$ interchanges $a_i$ and $b_i$ for each $i$. Using both $\rho$ and $\varepsilon$, we can send any vertex to any other. Thus $P$ is vertex-transitive.

\begin{figure}[htbp]
  \centering
  \begin{tikzpicture}[
  font=\small,
  vertex/.style={circle,fill=black,inner sep=0pt,outer sep=0pt,minimum size=4pt},
  every label/.style={inner sep=2pt},
  prism edge/.style={draw=black!75,line width=.65pt},
  subdivided edge/.style={line width=1.15pt},
  triangle/.style={pattern=north east lines,pattern color=black!38},
  prism core/.pic={
    \node[vertex,label=below left:$a_1$]  (-a1) at (0,0) {};
    \node[vertex,label=above left:$a_2$]  (-a2) at (0,2.30) {};
    \node[vertex,label=above right:$a_3$] (-a3) at (1.15,1.15) {};
    \node[vertex,label=below right:$b_1$] (-b1) at (3.70,0) {};
    \node[vertex,label=above right:$b_2$] (-b2) at (3.70,2.30) {};
    \node[vertex,label=above left:$b_3$]  (-b3) at (2.55,1.15) {};
    \draw[prism edge] (-a2) -- (-a3) -- (-a1);
    \draw[prism edge] (-b1) -- (-b2) -- (-b3) -- (-b1);
    \draw[prism edge] (-a2) -- (-b2);
    \draw[prism edge] (-a3) -- (-b3);
  }
]
\node[font=\large] at (1.40,2.98) {$A$};
\pic (A) {prism core};
\node[vertex,label=left:$r$] (Ar) at (-1.00,1.15) {};
\draw[prism edge] (A-a1) -- (A-b1);
\draw[subdivided edge] (A-a1) -- (Ar) -- (A-a2);

\begin{scope}[xshift=5.90cm]
    \node[font=\large] at (1.85,2.98) {$B$};
    \pic (B) {prism core};
    \node[vertex,label=below:$r$] (Br) at (1.85,-.75) {};
    \draw[prism edge] (B-a1) -- (B-a2);
    \draw[subdivided edge] (B-a1) -- (Br) -- (B-b1);
\end{scope}

\begin{scope}[on background layer]
\foreach \p in {A,B}
  \fill[triangle] (\p-b1.center) -- (\p-b2.center) -- (\p-b3.center) -- cycle;
\fill[triangle] (B-a1.center) -- (B-a2.center) -- (B-a3.center) -- cycle;
\end{scope}
\end{tikzpicture}
  \caption{Graphs $A$ and $B$ constructed by subdividing two kinds of edges of the prism.}
  \label{fig:A-and-B}
\end{figure}
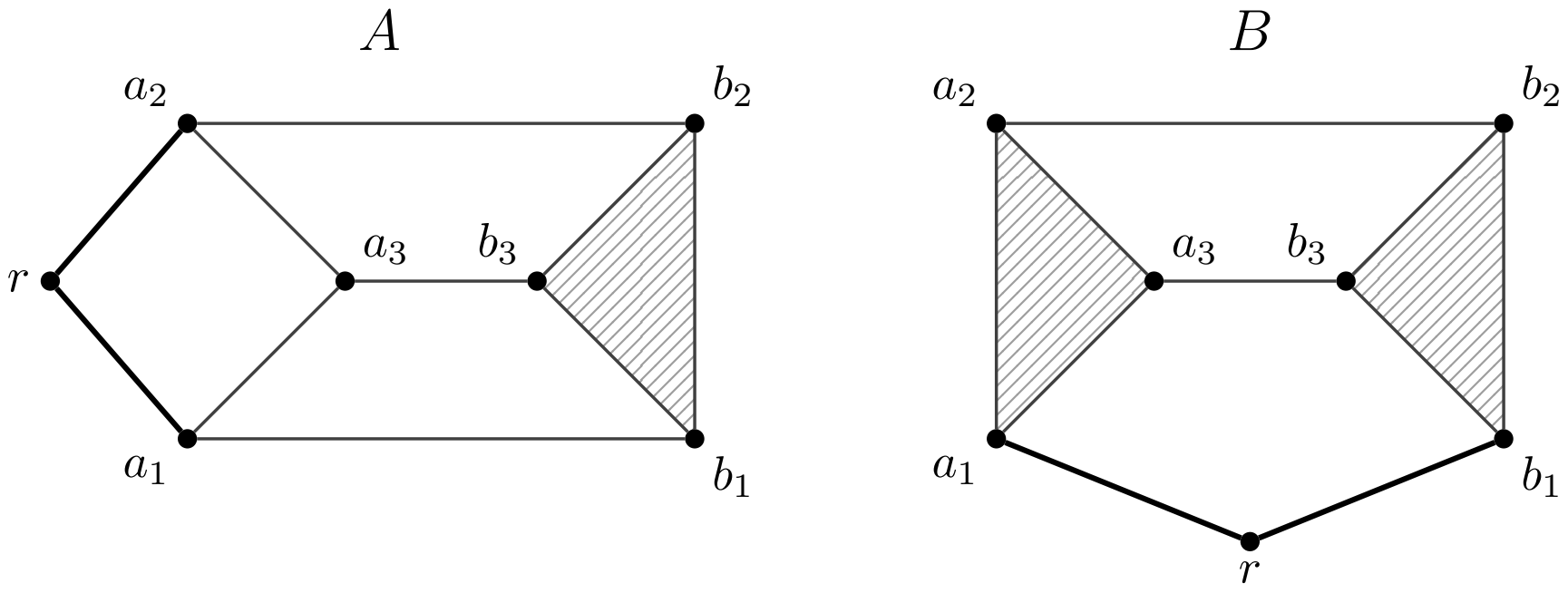

We construct two graphs from the prism $P$ by subdividing one edge of each kind. We form $A$ by subdividing $a_1a_2$, and $B$ by subdividing $a_1b_1$. In each graph we take the new vertex $r$ as the root, as shown in Figure~\ref{fig:A-and-B}.

\begin{lemma}\label{lem:roots}
The graphs $A$ and $B$ are non-isomorphic and have the same rooted law at $r$,
\[
  \lambda(A,r)=\lambda(B,r).
\]
\end{lemma}

\begin{proof}
Note that $A$ has one triangle and $B$ has two, so $A \ncong B$. Since $P$ is vertex-transitive, its rooted law is the same at every vertex. Let $\tau(P,a_1)=(0,\tau_2,\dots,\tau_6)$ and let $M\sim\Exp(2\beta)$ be independent of these times. Applying Lemma~\ref{lem:subdivide} to the two chosen edges gives
\[
  \tau(A,r) \eqd \tau(B,r) \eqd (0,M,M+\tau_2,\dots,M+\tau_6).
\]
\end{proof}

\section{A pair with the same total law}\label{sec:same-total-law}
\subsection{Gluing copies}\label{sec:gluing-lemma}

We can now use the rooted graphs from Lemma~\ref{lem:roots} to construct two graphs with the same total law. We use the fact that if a copy of $A$ or $B$ is glued at its root, an infection started outside the copy must enter through that root. Measured from the time of entry, the ordered infection times in the copy have the same law.

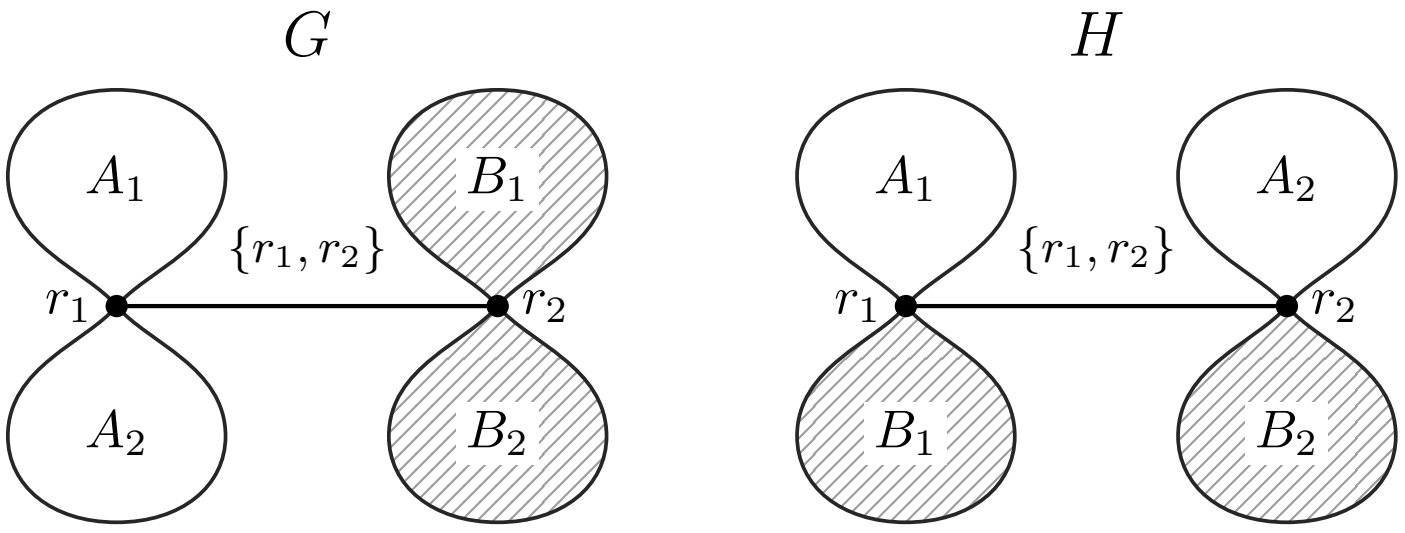
\begin{figure}[htbp]
  \centering
\newcommand{\gluedgraph}[5]{%
  \coordinate (left hub)  at (-1.26,0);
  \coordinate (right hub) at ( 1.26,0);
  \node[font=\large] at (0,1.80) {$#1$};
  \pic            at (left hub)  {copy=#2};
  \pic[yscale=-1] at (left hub)  {copy=#3};
  \pic            at (right hub) {copy=#4};
  \pic[yscale=-1] at (right hub) {copy=#5};
  \draw[line width=.8pt] (left hub)
    -- node[above=2pt,font=\footnotesize] {$\{r_1,r_2\}$} (right hub);
  \node[hub,label=left:$r_1$]  at (left hub) {};
  \node[hub,label=right:$r_2$] at (right hub) {};
}

\begin{tikzpicture}[
  font=\small,
  hub/.style={circle,fill=black,inner sep=0pt,minimum size=4.2pt},
  copy A/.style={fill=white},
  copy B/.style={pattern=north east lines,pattern color=black!38},
  every label/.style={inner sep=2pt},
  pics/copy/.style args={#1/#2}{code={
    \path[copy #1,draw=black!85,line width=.7pt] (0,0)
      .. controls (-.20,.24) and (-.72,.40) .. (-.72,.86)
      .. controls (-.72,1.19) and (-.43,1.43) .. (0,1.43)
      .. controls ( .43,1.43) and ( .72,1.19) .. ( .72,.86)
      .. controls ( .72,.40) and ( .20,.24) .. cycle;
    \node[fill=white,inner sep=1.7pt] at (0,.84) {$#1_{#2}$};
  }}
]
  \gluedgraph{G}{A/1}{A/2}{B/1}{B/2}
  \begin{scope}[xshift=5.22cm]
    \gluedgraph{H}{A/1}{B/1}{A/2}{B/2}
  \end{scope}
\end{tikzpicture}
  \caption{Graphs $G$ and $H$.}
  \label{fig:gluing}
\end{figure}

\begin{lemma}\label{lem:gluing}
Let $(A,a)$ and $(B,b)$ be rooted graphs with $\lambda(A,a)=\lambda(B,b)$. Glue two copies of $A$ and two copies of $B$ by their roots to the endpoints of an edge $\{r_1,r_2\}$:
\begin{itemize}
  \item $G$ has two copies of $A$ glued at $r_1$ and two copies of $B$ glued at $r_2$.
  \item $H$ has one copy of $A$ and one copy of $B$ glued at each of $r_1$ and $r_2$.
\end{itemize}
Then there is a bijection $\phi\colon V(G)\to V(H)$ such that
\[
  \lambda(G,s)=\lambda(H,\phi(s)) \qquad\text{for every }s\in V(G).
\]
In particular,
\[
  \Lambda(G)=\Lambda(H).
\]
\end{lemma}
Figure~\ref{fig:gluing} shows both graphs.

\begin{proof}
Pair the copies of $A$ in $G$ with those in $H$, and likewise for $B$. Match their non-root vertices by rooted isomorphisms, and match $r_i$ in $G$ with $r_i$ in $H$. This defines a bijection $\phi$. Use the same weight $X$ for the edge $\{r_1,r_2\}$ in both graphs.

Suppose $s$ is a non-root vertex. Use the same weights on corresponding edges of its copy and the copy containing $\phi(s)$. Each copy meets the rest of its graph only at its root, so the infection times within the two copies agree, including the time $T$ at which their roots are reached.

In each graph, the infection enters the other copy glued to the same root at time $T$. At time $T+X$, it reaches the opposite endpoint and enters the two copies glued there. Measured from their respective times of entry, these three copies give independent lists of positive infection times with the same law by assumption. The lists, $X$, and the times in the seed copy depend on disjoint sets of edge weights. Thus sorting the combined times gives $\lambda(G,s)=\lambda(H,\phi(s))$.

If $s$ is an endpoint, the infection begins to spread through the two copies glued to $s$ at time zero. At time $X$, it crosses the edge $\{r_1,r_2\}$ and enters the two copies at the opposite endpoint. The same argument gives equality of the rooted laws. Averaging over all seeds gives $\Lambda(G)=\Lambda(H)$.
\end{proof}

\subsection{Pairs of graphs with the same total law}\label{sec:pairs}

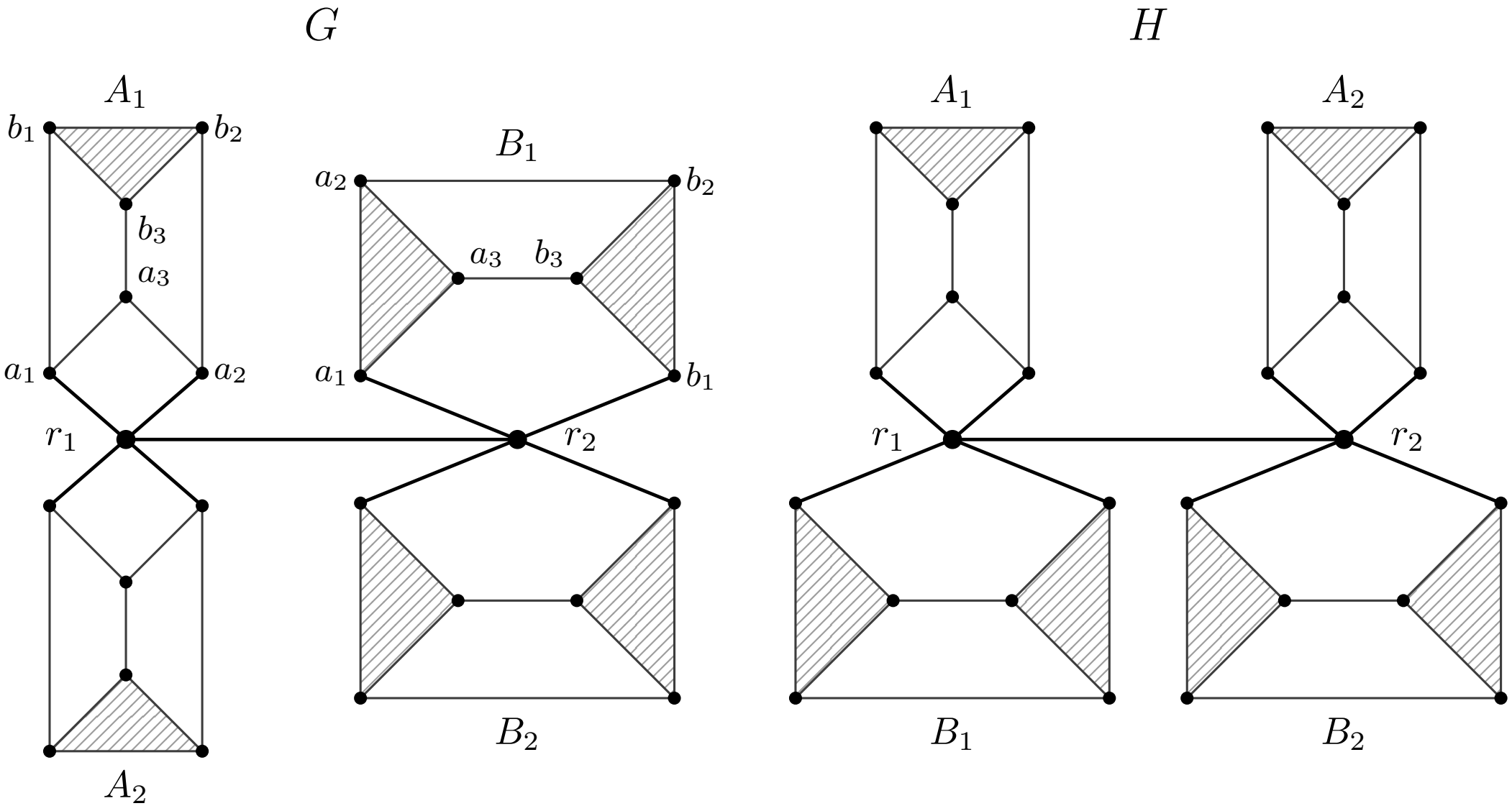
\begin{figure}[htbp]
  \centering

\newcommand{\prismbase}[2]{%
  \begin{scope}[shift={(#1,#2)}]
    \coordinate (-a1) at (0,0);
    \coordinate (-a2) at (0,2.30);
    \coordinate (-a3) at (1.15,1.15);
    \coordinate (-b1) at (3.70,0);
    \coordinate (-b2) at (3.70,2.30);
    \coordinate (-b3) at (2.55,1.15);
  \end{scope}
  \fill[triangle] (-b1) -- (-b2) -- (-b3) -- cycle;
}

\newcommand{\finishprism}{%
  \draw[prism edge] (-a2) -- (-a3) -- (-a1);
  \draw[prism edge] (-b1) -- (-b2) -- (-b3) -- (-b1);
  \draw[prism edge] (-a2) -- (-b2);
  \draw[prism edge] (-a3) -- (-b3);
  \foreach \v in {a1,a2,a3,b1,b2,b3}
    \node[vertex] at (-\v) {};
}

\newcommand{\startpanel}[1]{%
  \coordinate (#1-r1) at (0,0);
  \coordinate (#1-r2) at (3.60,0);
  \draw[line width=.9pt] (#1-r1) -- (#1-r2);
  \node[font=\large] at (1.80,3.82) {$#1$};
}

\begin{tikzpicture}[
  font=\small,
  triangle/.style={pattern=north east lines,pattern color=black!38},
  prism edge/.style={draw=black!76,line width=.58pt},
  subdivided edge/.style={line width=.9pt},
  vertex/.style={circle,fill=black,inner sep=0pt,minimum size=3.4pt},
  hub/.style={vertex,minimum size=5pt},
  vertex label/.style={font=\footnotesize,inner sep=2.8pt},
  A above/.style={rotate=90,yscale=-1,scale=.61},
  A below/.style={rotate=-90,yscale=-1,scale=.61},
  B above/.style={scale=.78},
  B below/.style={rotate=180,scale=.78},
  pics/A/.style={code={
    \prismbase{1}{-1.15}
    \draw[prism edge] (-a1) -- (-b1);
    \draw[subdivided edge] (-a1) -- (0,0) -- (-a2);
    \finishprism
    \node at (5.24,0) {$A_{#1}$};
  }},
  pics/B/.style={code={
    \prismbase{-1.85}{.75}
    \fill[triangle] (-a1) -- (-a2) -- (-a3) -- cycle;
    \draw[prism edge] (-a1) -- (-a2);
    \draw[subdivided edge] (-a1) -- (0,0) -- (-b1);
    \finishprism
    \node at (0,3.47) {$B_{#1}$};
  }}
]
  \startpanel{G}
  \pic[A above] (GA1) at (G-r1) {A=1};
  \pic[A below] (GA2) at (G-r1) {A=2};
  \pic[B above] (GB1) at (G-r2) {B=1};
  \pic[B below] (GB2) at (G-r2) {B=2};

  \begin{scope}[xshift=7.60cm]
    \startpanel{H}
    \pic[A above] (HA1) at (H-r1) {A=1};
    \pic[B below] (HB1) at (H-r1) {B=1};
    \pic[A above] (HA2) at (H-r2) {A=2};
    \pic[B below] (HB2) at (H-r2) {B=2};
  \end{scope}

  \foreach \i/\side in {1/left,2/right} {
    \node[vertex label,\side] at (GA1-a\i) {$a_\i$};
    \node[vertex label,\side] at (GA1-b\i) {$b_\i$};
    \node[vertex label,left]  at (GB1-a\i) {$a_\i$};
    \node[vertex label,right] at (GB1-b\i) {$b_\i$};
  }
  \node[vertex label,above right] at (GA1-a3) {$a_3$};
  \node[vertex label,below right] at (GA1-b3) {$b_3$};
  \node[vertex label,above right] at (GB1-a3) {$a_3$};
  \node[vertex label,above left]  at (GB1-b3) {$b_3$};

  \foreach \panel in {G,H} {
    \node[hub] at (\panel-r1) {};
    \node[hub] at (\panel-r2) {};
    \node[left=12pt,inner sep=0pt]  at (\panel-r1) {$r_1$};
    \node[right=12pt,inner sep=0pt] at (\panel-r2) {$r_2$};
  }
\end{tikzpicture}
  \caption{The pair $G$ and $H$ formed from copies of $A$ and  $B$ on $26$ vertices.}
  \label{fig:pair}
\end{figure}

By Lemma~\ref{lem:roots}, the rooted graphs $(A,r)$ and $(B,r)$ have the same rooted law. Applying Lemma~\ref{lem:gluing} to them gives two connected graphs $G$ and $H$ shown in Figure~\ref{fig:pair}, with $\Lambda(G)=\Lambda(H)$.

To show $G \ncong H$, we count the triangles on either side of the edge $e=r_1r_2$. Since every other edge lies on a cycle in a copy of $A$ or $B$, edge $e$ is the unique bridge in each graph. An isomorphism from $G$ to $H$ therefore preserves the two triangle counts.

\begin{figure}[htbp]
  \centering
\newcommand{\drawcomponent}[5]{%
  \begin{scope}[shift={(#1,0)}]
    \pic             {copy=#3};
    \pic[rotate=180] {copy=#4};
    \fill (0,0) circle[radius=2.1pt];
    \node[right=3pt,font=\small] at (0,0) {$r_{#2}$};
    \draw[count arrow] (0,-1.50) -- (0,-1.77);
    \node[anchor=north,inner sep=2pt] at (0,-1.80) {$#5$ triangles};
  \end{scope}%
}

\begin{tikzpicture}[
  font=\small,
  copy A/.style={fill=white},
  copy B/.style={pattern=north east lines,pattern color=black!38},
  count arrow/.style={draw=black!65,line width=.45pt,
                      -{Stealth[length=3.5pt,width=3pt]}},
  pics/copy/.style args={#1/#2}{code={
    \path[copy #1,draw=black!85,line width=.7pt] (0,0)
      .. controls (-.20,.24) and (-.72,.40) .. (-.72,.86)
      .. controls (-.72,1.19) and (-.43,1.43) .. (0,1.43)
      .. controls ( .43,1.43) and ( .72,1.19) .. ( .72,.86)
      .. controls ( .72,.40)  and ( .20,.24)  .. cycle;
    \node[fill=white,inner sep=1.7pt] at (0,.84) {$#1_{#2}$};
  }}
]
\node[font=\large] at (0,1.83) {$G-e$};
\drawcomponent{-1.04}{1}{A/1}{A/2}{2}
\drawcomponent{ 1.04}{2}{B/1}{B/2}{4}

\node[font=\Large] at (2.70,0) {$\ncong$};

\begin{scope}[xshift=5.40cm]
\node[font=\large] at (0,1.83) {$H-e$};
\drawcomponent{-1.04}{1}{A/1}{B/1}{3}
\drawcomponent{ 1.04}{2}{A/2}{B/2}{3}
\end{scope}
\end{tikzpicture}
  \caption{After deleting $r_1r_2$, the components have $2$ and $4$ triangles in $G$ and $3$ each in $H$.}
  \label{fig:components}
\end{figure}
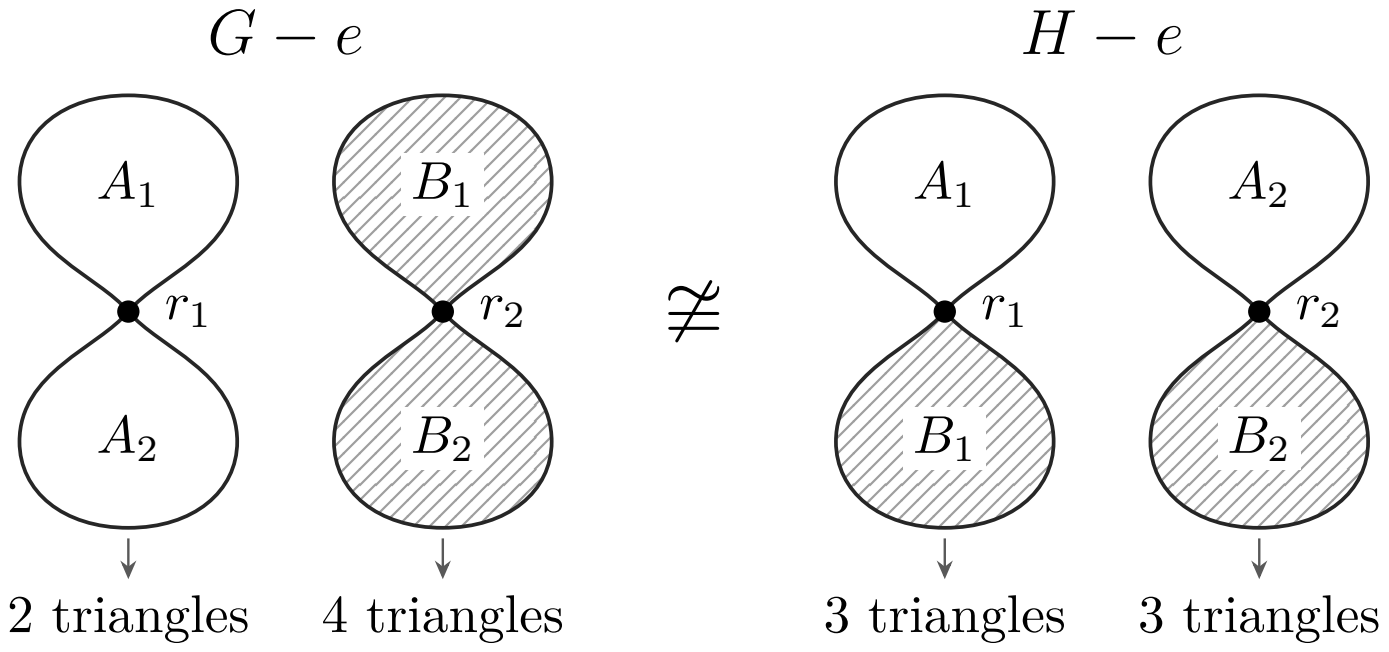

Deleting $e$ from $G$ leaves two copies of $A$ joined at their roots in one component and two copies of $B$ in the other. In $H$, each component consists of one copy of $A$ and one of $B$, as shown in Figure~\ref{fig:components}.

Joining two copies at a single vertex creates no new triangles, so their triangle counts add. Since $A$ has one triangle and $B$ has two, the components of $G-e$ contain $2$ and $4$ triangles. Each component of $H-e$ contains $3$. Hence $G\ncong H$.

The next diameter argument completes the proof for all $n \ge 26$. For each $\ell\ge 1$, replace the bridge $r_1r_2$ by a path of $\ell$ edges to obtain graphs $G_\ell$ and $H_\ell$ on $26+(\ell-1)=\ell+25$ vertices. Extend the bijection of Lemma~\ref{lem:gluing} by matching the internal path vertices in order from $r_1$. For a seed outside the path, the same coupling applies by matching the successive path-edge weights starting from the root of the seed's copy in each graph. For a seed on the path, use identical weights on corresponding path edges. The endpoints are then reached at matching times, and the four attached copies contribute independent lists of infection times, measured from those endpoint times, with the common rooted law. Thus the rooted laws agree for every pair of corresponding seeds and every $\beta>0$. Averaging gives $\Lambda(G_\ell)=\Lambda(H_\ell)$.

It remains to compute the diameters. The greatest graph distance from the root is $3$ in $A$ and $2$ in $B$. Two vertices on the same side of the joining path are therefore at distance at most $6$, and any pair involving a path vertex is at distance at most $\ell+3$. Between opposite sides, the maximum is attained by taking a vertex farthest from the root at each end. Since $G_\ell$ has two copies of $A$ at one end and two of $B$ at the other, while $H_\ell$ has a copy of $A$ at each end, we obtain
\[
  \operatorname{diam}(G_\ell)=3+\ell+2=\ell+5,
  \qquad
  \operatorname{diam}(H_\ell)=3+\ell+3=\ell+6.
\]
These diameters range over all pairs $(d,d+1)$ with integer $d\ge6$. Taking $\ell=n-25$ proves Theorem~\ref{thm:main}.

Theorem~\ref{thm:main} gives a pair of non-isomorphic graphs with the same total law. The ambiguity can be much greater. Instead of a path, we can use a cycle and arrange arbitrarily many copies of $A$ and $B$ around it. Changing their order can change the isomorphism class of the graph without affecting its total law.

\begin{corollary}
For every $m\ge 2$, there are at least $2^m/(4m)$ pairwise non-isomorphic connected simple graphs on $14m$ vertices with the same total law.
\end{corollary}

\begin{proof}
Take a cycle on vertices $v_1,\dots,v_{2m}$ in cyclic order. For each $i=1,\dots,m$, glue a copy $A_i$ of $A$ and a copy $B_i$ of $B$ by their roots to $v_{2i-1}$ and $v_{2i}$, in either order. This gives $2^m$ arrangements on the labelled cycle. The cycle vertices and the six non-root vertices of each copy form a common vertex set of size $2m+6\cdot 2m=14m$.

The vertices of the cycle have degree four, whereas all other vertices have degree three. Hence any isomorphism between two arrangements restricts to a rotation or reflection of the cycle. Deleting the edges of the cycle leaves the attached copies as connected components. Since $A\ncong B$, the isomorphism must map copies of $A$ to copies of $A$ and likewise for $B$, so this rotation or reflection determines one arrangement from the other. There are $2m$ rotations and $2m$ reflections, so each isomorphism class contains at most $4m$ arrangements, giving the required bound.

To compare two arrangements, fix a seed $s$. Suppose first that $s$ lies on the cycle. Condition on the edge weights of the cycle, which determine when each root is infected. As in the proof of Lemma~\ref{lem:gluing}, the copies then contribute independent lists of positive infection times, measured from the times their roots are reached. By Lemma~\ref{lem:roots}, these lists have the same law whether the copies are of $A$ or $B$. Thus the rooted law at $s$ is independent of the arrangement.

Now suppose that $s$ lies outside the cycle, in a copy $C$, the same $A_i$ or $B_i$ in both arrangements. Condition on the edge weights in $C$. These determine all infection times in $C$, including the time at which the infection reaches the cycle. Rotate one cycle to align the roots of $C$ in the two arrangements. The preceding argument now applies to the cycle with a copy at every vertex except this root. Thus the conditional laws of the ordered infection times agree, and hence so do the rooted laws at $s$. Averaging over all seeds gives equality of the total laws.
\end{proof}

Choose one graph from each isomorphism class and suppose the true graph is drawn uniformly from the resulting $N$ graphs. Even if we know its total law exactly, all $N$ graphs remain equally likely. Thus the optimal probability of choosing the correct graph is $1/N\le 4m/2^m$, which tends to zero exponentially fast in $n=14m$.

\begin{remark}
Theorem~\ref{thm:main} shows that $26$ vertices suffice. It remains open to determine the smallest $n$ for which two non-isomorphic connected simple graphs on $n$ vertices have the same total law.
\end{remark}

\paragraph{Acknowledgments} Marko Lalovic acknowledges financial support from Northeastern University London through a PhD studentship.

\bibliographystyle{plainurl}
\bibliography{references}

\end{document}